\documentclass[12pt]{amsart}

\usepackage[usenames,dvipsnames]{pstricks}
\usepackage{epsfig}
\usepackage{pst-grad} 
\usepackage{pst-plot} 
\usepackage{pst-node}
\usepackage{pst-tree}
\usepackage{tikz}
\usetikzlibrary{shapes, arrows}
\usepackage{tkz-graph}
\usepackage{tkz-berge}
\usepackage[all]{xy}
\graphicspath{{fig/}}
\usepackage{subfig}
\usepackage{enumerate}
\usepackage{amsfonts,amssymb,amscd,amsmath,enumerate,verbatim,calc}
\usepackage{graphicx}

\theoremstyle{plain}
\newtheorem{theorem}{Theorem}[section]
\newtheorem{lemma}[theorem]{Lemma}
\newtheorem{corollary}[theorem]{Corollary}

\newtheorem{proposition}[theorem]{Proposition}
\theoremstyle{definition}

\newcommand{\T}{\mathrm}

\newcommand{\Z}{\mathbb{Z}}
\newcommand{\F}{\mathbb{F}}

\begin{document}


\title[Vertex-arboricity and arboricity of unit graphs]{Commutative rings with unit graphs of small vertex-arboricity}


\author[Mohammadian]{A. Mohammadian}

\address{A. Mohammadian, Department of Pure Mathematics, Ferdowsi University of Mashhad, Mashhad, Iran.}

\email{abbasmohammadian1248@gmail.com}

\author[Sanusha]{S. Sanusha}

\address{S. Sanusha, Department of Mathematics, Pondicherry University, Puducherry-605 014, India.}

\email{sanushasaji97@gmail.com}

\author[Asir]{T. Asir$^{*}$}
\address{T. Asir, Department of Mathematics, Pondicherry University, Puducherry-605 014, India.}
\email{asir@pondiuni.ac.in}

\let\thefootnote\relax\footnotetext{*Corresponding Author: T. Asir -- {\tt asir@pondiuni.ac.in}}


\begin{abstract} 
This article primarily aims to investigate the arboricity of the unit graph associated with a commutative ring. It provides a characterization, up to isomorphism, of all finite commutative rings whose unit graphs have a vertex-arboricity or an edge-arboricity of at most two.
\end{abstract}






\thanks{The research of T. Asir was in part supported by a grant from The Council of Scientific and Industrial Research, India (CSIR Project -- Ref. 25/0323/23/EMR-II)}


\maketitle


\section{Introduction}
Let $G=(V,E)$ be a simple graph. The \textit{vertex-arboricity} of $G$, denoted by $va(G)$, is defined as the minimum number of subsets into which the vertex set of $G$ can be partitioned such that each subset induces an acyclic graph. This concept was first introduced by Chartrand et al.~\cite{Chartrand+Kronk+Wall} in 1968, who established that $va(G)\leq \left\lceil \frac{1+\Delta(G)}{2}\right\rceil$ for every graph $G$ and $va(G)\leq 3$ for all planar graphs.
In 1969, Chartrand et al.~\cite{Chat69} demonstrated the tightness of the bound for planar graphs by constructing a planar graph with vertex-arboricity equal to 3. This led to an intriguing problem of identifying sufficient conditions under which a planar graph $G$ satisfies $va(G)\leq 2$. 
Notably, Chen et al.~\cite{CH12} proved that every planar graph $G$ without intersecting 3-cycles satisfies $va(G)\leq 2$ by resolving a conjecture put forth in~\cite{RA08}. 
One can refer to ~\cite{HA89,YA07} for early research on vertex-arboricity. To view the recent works, see~\cite{ZH24,ZCCW22}. Note that a graph with no cycles is a forest, and it has vertex-arboricity one. 

The \textit{arboricity} (edge version) of a graph $G$, denoted by $\nu(G)$, is defined as the minimum number of forests required to cover all the edges of $G$. In other words, it is the smallest number $\nu(G)$ such that $G$ can be decomposed into $\nu(G)$ subgraphs, each of which is a forest, with every edge of $G$ belonging to exactly one of these subgraphs. The concept of arboricity was first introduced by Nash-Williams~\cite{Nash-Williams} in 1964.

In recent decades, the exploration of algebraic structures through the lens of graph theory has emerged as an exciting area of research. For an in-depth discussion, readers can refer to a recent book on the subject~\cite{AAAT21}. The concept of a graph associated with the units of $\mathbb{Z}_n$ was first proposed by Grimaldi~\cite{R.P.Grimaldi} in 1990. However, the current definition and the term \lq\lq unit graph\rq\rq were formally introduced by Ashrafi et al.~\cite{Ashrafi+Maimani+Pournaki+Yassemi} in 2010. 
The \textit{unit graph} of a commutative ring $R$, denoted $G(R)$, is a simple graph where the vertex set consists of all elements of $R$, and two distinct vertices $x, y \in R$ are adjacent if and only if $x + y \in U(R)$, where $U(R)$ represents the set of all units in $R$. For further results on unit graphs, readers may refer to ~\cite{Das+Maimani+Pournaki+Yassemi, ARV22, ATT14}.

We recall some essential definitions and notations from graph theory. A \textit{complete graph}, denoted $K_n$, is one where every pair of distinct vertices is adjacent. On the other hand, a graph with no edge is called \textit{totally disconnected}. A \textit{bipartite graph} $G$ has its vertex set partitioned into two subsets $V_1$ and $V_2$, with edges only between vertices in $V_1$ and $V_2$. If all possible such edges are present, then $G$ is a \textit{complete bipartite graph}, denoted $K_{r,s}$, where $|V_1| = r$ and $|V_2| = s$. The cycle graph on $n$ vertices is denoted by $C_n$. A graph without any cycles is acyclic; an acyclic graph is a forest, and a connected acyclic graph is a tree. The \textit{degree} of a vertex $v$ in $G$ is denoted by $deg_G(v)$. The \textit{minimum and maximum degrees} in $G$ are $\delta(G)$ and $\Delta(G)$, respectively. A graph is \textit{$r$-regular} if every vertex has degree $r$. The \textit{neighborhood set} of $v\in V(G)$ is denoted by $N_G(v)$. For a subset $S \subset V(G)$, the \textit{induced subgraph}, denoted by $\left\langle S \right\rangle$, has $S$ as its vertex set and all edges of $G$ with both endpoints in $S$. 
A \textit{coloring} of the vertices of $G$ is a function that assigns a color to each vertex such that no two adjacent vertices share the same color. The \textit{clique number}, denoted by $\omega(G)$, represents the maximum number of vertices that induce a complete subgraph in $G$.
The operation of \textit{edge subdivision} for an edge $e=uv$ involves removing $e$ from the graph $G$ and adding two new edges, $uw$ and $wv$, by introducing a new vertex $w$. This process results in a new graph. A graph obtained from $G$ through a series of edge subdivision operations is referred to as a \textit{subdivision} of $G$. It is evident that the vertex-arboricity of a graph remains unchanged in its subdivision.

Throughout this article, let $R$ be a finite commutative ring with a nonzero identity element $1$. We denote by $U(R)$, $Z(R)$, and $J(R)$ the set of units, zero-divisors, and the Jacobson radical of $R$, respectively.
The characteristic of $R$, denoted $char(R)$, is the smallest positive integer $k$ such that $k \cdot 1=0$ in $R$. It is worth noting that every finite commutative ring is isomorphic to a direct product of finite local rings. Thus, we can write $R\cong R_1\times \cdots \times R_n$ where each $R_i$, $1\leq i\leq n$, is a local ring with maximal ideal $\mathfrak{m}_i$. Also, $U(R) = U(R_1) \times \cdots \times U(R_n)$ and $J(R) = \mathfrak{m}_1 \times \cdots \times \mathfrak{m}_n$. Furthermore, $R/J(R) = R_1/\mathfrak{m}_1 \times \cdots \times R_n/\mathfrak{m}_n$.
We use $\mathbb{Z}_k$ and $\mathbb{F}_k$ to denote the ring of integers modulo $k$ and the field with $k$ elements, respectively. For a rational number $\ell$, $\lceil \ell \rceil$ represents the smallest integer greater than or equal to $\ell$, while $\lfloor \ell \rfloor$ represents the largest integer less than or equal to $\ell$.

The main purpose of this paper is to characterize all finite commutative rings whose unit graphs have a vertex-arboricity and an arboricity of at most two. 
All finite commutative rings in which the vertex-arboricity of the unit graph is 1 and 2 are outlined in Theorem~\ref{forest in unit graph} and Theorem~\ref{vertex-arboricity-two |R/m|>2}, respectively. Additionally, all finite commutative rings with arboricity of unit graphs of 1 and 2 are listed by Theorem~\ref{arb1} and Theorem~\ref{arboricity-2}, respectively.   

\section{Preliminaries}                               
Formally, the \textit{vertex-arboricity} of a graph $G$, denoted as $va(G)$, is defined as the smallest positive integer $k$ such that the vertex set $V(G)$ can be partitioned into $k$ subsets $V_1,\ldots,V_k$, where each subgraph $\left\langle V_i \right\rangle$ is a forest for $i \in \{1, \ldots, k\}$. These subsets $V_1,  \ldots, V_k$ are referred to as a \textit{vertex-arboricity partition} of $G$. Alternatively, vertex-arboricity can be interpreted as a vertex coloring $f$ using $k$ colors such that $\left\langle f^{-1}(i)\right\rangle$ forms an acyclic subgraph for every $i \in \{1, \ldots, k\}$.

Let us first review some fundamental information that will be used throughout the remainder of the study regarding the vertex-arboricity of a graph.

\begin{proposition}\cite{Chartrand+Kronk+Wall}\label{vertex-arboricity of complete graph}
For integers $m,n\geq 1$, the following holds true:
\begin{itemize} 
\item[{\rm (i).}] $va(G)=1$ if and only if $G$ is acyclic.
\item[{\rm (ii).}] $va(C_n)=2$ where $n\geq 3$. 
\item[{\rm (iii).}] $va(K_n)=\left\lceil \frac{n}{2} \right\rceil$.
\item[{\rm (iv).}] $ va(K_{m,n})=
\begin{cases} 
1 & \text{if } m=n=1, \\
2 & \text{otherwise}.

\end{cases}  $
\end{itemize}
\end{proposition}

\begin{proposition}\cite[Lemma 1]{Chang+Chen+Chen}\label{bound}
Let $G$ be the disjoint union of graphs $G_1,G_2,\dots,G_k$. Then $va(G)= \underset{1\leq i\leq k}\max  ~ va(G_i).$
\end{proposition}

Let us review the required findings on the unit graph of a commutative ring. 
\begin{proposition}\cite[Proposition 2.4]{Ashrafi+Maimani+Pournaki+Yassemi} \label{degree in unit graph}
Let $R$ be a finite commutative ring. Then the following statements hold for the unit graph of $R$:
\begin{itemize}
\item[\rm (i).] If $2\notin U(R)$, then the unit graph $G(R)$ is a $|U(R)|$-regular graph.
\item[\rm (ii).] If $2\in U(R)$, then $\T{deg}(x) =|U(R)| -1$ for every $x\in U(R)$ and $\T{deg}(x) =\\ |U(R)|$ for every vertex $x\notin U(R)$.
\end{itemize}
\end{proposition}

\begin{proposition} \cite[Lemma 2.7]{Ashrafi+Maimani+Pournaki+Yassemi} \label{JRandGR}
Let $R$ be a commutative ring and $J(R)$ be its Jacobson radical. For $x, y \in R$, if $x + J(R)$ and $y + J(R)$ are adjacent in $G(R/J(R))$, then every element of $x + J(R)$ is adjacent to every element of $y + J(R)$ in $G(R)$.
\end{proposition}

All commutative rings with complete bipartite unit graphs are described in Proposition~\ref{bipartite graph}.  
\begin{proposition}\cite[Theorem 3.5]{Ashrafi+Maimani+Pournaki+Yassemi}\label{bipartite graph} 
Let $R$ be a commutative ring and $\mathfrak{m}$ be a maximal ideal of $R$ such that $|R/\mathfrak{m}|=2$. Then $G(R)$ is a bipartite graph. Moreover, the unit graph $G(R)$ is a complete bipartite graph if and only if $R$ is a local ring.
\end{proposition}

Keep in mind that $va(H)\leq va(G)$ if $H$ is a subgraph of a graph $G$. This fact together with $va(K_n)=\left\lceil \frac{n}{2} \right\rceil$, yields $va(G)\geq \left\lceil \frac{ \omega(G)}{2} \right\rceil$, where $\omega(G)$ represents the clique number of $G$. 
Characterizing all finite commutative rings $R$ with $va(G(R))\leq 2$ is the goal of this article. For any graph $G$, $\omega(G)\leq 4$ if $va(G)\leq 2$. Meanwhile, the clique number of the unit graph of a finite commutative ring was found by Maimani et al.~\cite{Maimani+Pournaki+Yassemi} and the same is given below for the ready reference.

\begin{proposition}\cite{Maimani+Pournaki+Yassemi}\label{clique of unit graph}
For a given finite commutative ring $R$, we write $R\cong R_1\times R_2\times \dots \times R_n$, where every $R_i$ is a local ring with maximal ideal $\mathfrak{m_i}$. 
If $2\notin U(R)$, by reordering, $char(R_i)=2$ for all $i\in \{1,\ldots,k\}$ and $char(R_i)\neq 2$ for all $i\in \{k+1,\ldots,n\}$. 
Then
\[
\omega(G(R))= \left\{ 
\begin{array}{ll}
\frac{1}{2^n}\prod_{i=1}^{n}  \left( |R_i|-|\mathfrak{m_i}| \right)+n & \text{if } 2\in U(R)\\
\underset{1\leq i\leq k}{\min} |R_i/ \mathfrak{m_i}| & \text{if } 2\notin U(R).
\end{array} \right. \]
\end{proposition}

\section{When $va(G(R))\leq 2$}  
In this section, we completely characterize all finite commutative rings $R$ for which the vertex-arboricity of the unit graph of $R$ is at most two. 
We begin by characterizing unit graphs with vertex-arboricity one. 
\begin{theorem}\label{forest in unit graph}
Let $R$ be a finite commutative ring. Then $va(G(R))=1$ if and only if $R\cong \Z_3$ or $\underbrace{\Z_2\times \cdots \times \Z_2}_{\ell-{\text times}}$ where $\ell \in \Z^+$.
\end{theorem}
\begin{proof} ($\Rightarrow$): 
Suppose $va(G(R))=1$. Then, by Proposition~\ref{vertex-arboricity of complete graph}(i), we have that $G(R)$ is a forest and so $G(R)$ has a vertex of degree 1.  Since $R$ is finite, write $R\cong R_1\times \cdots \times R_n$ where each $R_i$, $1\leq i\leq n$, is local.      

If $2\notin U(R)$, then by Proposition~\ref{degree in unit graph}, $G(R)$ is $1$-regular. That is $|U(R)|=1$. Since $U(R)\cong U(R_1)\times \cdots \times U(R_n)$, we have $U(R_i)=1$ for all $i\in \{1,\ldots,n\}$. Thus $R\cong \underbrace{\Z_2\times \cdots \times \Z_2}_{\ell-{\text times}}$ where $\ell \in \Z^+$.  

If $2\in U(R)$, then by Proposition~\ref{degree in unit graph}, $|U(R)|\in \{1,2\}$. Note that $1,2\in U(R)$. Therefore $|U(R)|=2$. That is $|U(R_j)|=2$ for some $j\in \{1,\ldots,n\}$ and $|U(R_i)|=1$ for all $1\leq i\neq j\leq n$. This implies that $R_j \cong \Z_3$ and $R_i\cong \Z_2$ for all $1\leq i\neq j\leq n$. If $n\geq 2$, then $2\notin U(R)$, a contradiction. Hence $R\cong \Z_3$.  

($\Leftarrow$): Since $G(\Z_3)=P_3$, a path on 3 vertices, we have $va(G(\Z_3))=1$. Note that $G(\Z_2\times \Z_2\times S)$ is the vertex-disjoint union of two copies of $G(\Z_2\times S)$ for any ring $S$. Now, by Proposition~\ref{bound}, $va(G(\Z_2\times \Z_2\times S))=va(G(\Z_2\times S))$. Thus $va(G(\underbrace{\Z_2\times \cdots \times \Z_2}_{\ell-{\text times}}))=va(G(\Z_2\times \Z_2))=1$.   
\end{proof}

A finite commutative ring for which the unit graph is a forest is also described by Theorem~\ref{forest in unit graph}. 

The characterization of vertex-arboricity 2 unit graphs will be discussed next. By proving a sequence of lemmas, we shall demonstrate the main result, Theorem~\ref{vertex-arboricity-two |R/m|>2}.

Let $R$ be a finite commutative ring. If $R$ has a maximal ideal $\mathfrak{m}$ such that $|R/\mathfrak{m}|=2$, then $G(R)$ is a bipartite graph according to Proposition~\ref{bipartite graph}. Consequently, $va(G(R))\leq 2$. The following result is implied by this fact and Theorem~\ref{forest in unit graph}. 

\begin{proposition}\label{vertex-arboricity-two |R/m|=2}
Let $R$ be a finite commutative ring. Let $|R/\mathfrak{m}|=2$ for some maximal ideal $\mathfrak{m}$ of $R$. Then $va(G(R))=2$ if and only if $R\not\cong \underbrace{\Z_2\times \cdots \times \Z_2}_{\ell-{\text times}}$ for any $\ell \in \Z^+$.
\end{proposition}

Thus, by Proposition~\ref{vertex-arboricity-two |R/m|=2}, for the ring $R \cong \mathbb{Z}_{2^k} \times R_1 \times \cdots \times R_n$, where $R_1, \ldots, R_n$ are local rings and $k \in \mathbb{N}$, we have $va(G(R))=2$.

Recall that for any graph $G$, it holds that $\omega(G) \leq 4$ whenever $va(G) \leq 2$. Therefore, in the following result, we apply Proposition~\ref{clique of unit graph} to identify the possible commutative rings $R$ for which $va(G(R))=2$.

In what follows, we denote the collection of eight rings as $$\mathcal{R}:=\left\{\F_4, \Z_5, \Z_7, \Z_9, \Z_3[x]/ (x^2), \Z_3\times \Z_3, \Z_3\times \Z_5, \Z_3\times \Z_3\times \Z_3\right\}.$$ 
      
\begin{proposition}\label{isomorphic}
Let $R$ be a finite commutative ring with $|R / \mathfrak{m}|\geq 3$ for all maximal ideals $\mathfrak{m}$ of $R$. If $va(G(R))=2$, then $R\in \mathcal{R}$. 
\end{proposition}                       
\begin{proof} 
Write $R\cong R_1\times\cdots \times R_n$ where every $R_i$ is a local ring with maximal ideal $\mathfrak{m_i}$. 
Assume that $va(G(R))=2$. Then $\omega(G(R))\leq 4$.

\noindent \textbf{Case 1:} 
Suppose $n=1$. 

Assume that $2\in U(R)$. Since $\omega(G(R))\leq4$, by Proposition~\ref{clique of unit graph}, we have $|R|-|\mathfrak{m}|=|U(R)|\leq6$. Thus, by \cite{Redmond}, $R$ is isomorphic to one of the following rings:
	\[\Z_2, \Z_3,  \Z_4,  \Z_2[x]/(x^2),  \F_4,  \Z_5,  \Z_7,  \Z_8, \Z_2[x]/(x^3),\]
	\[ \Z_4[x]/(2x, x^2-2),  \Z_2[x, y]/ (x, y)^2, \Z_4[x]/(2, x)^2,\Z_9, \Z_3[x]/(x^2).\]
	But, by assumption, $|R/\mathfrak{m}|\geq3$ and $va(G(R))\neq 1$. Therefore 	$$R\cong \F_4, \Z_5, \Z_7, \Z_9 \text{ or } \Z_3[x]/(x^2).$$

Assume that $2\notin U(R)$. Then by Proposition~\ref{clique of unit graph}, $char(R)=2$ and $|R / \mathfrak{m}| \leq 4$. So $|R / \mathfrak{m}| \in \{3,4\}$ with $char(R)=2$. This implies that $|R / \mathfrak{m}|=4.$ Let $R / \mathfrak{m}=\{\mathfrak{m},1+\mathfrak{m},a+\mathfrak{m},b+\mathfrak{m}\}$ for some $a,b\in R$. Since $2_R\in Z(R)=\mathfrak{m}$, any two elements in a coset of $R / \mathfrak{m}$ are not adjacent in $G(R)$. That is, the subgraph induced by the vertices of any coset of $R / \mathfrak{m}$ is totally disconnected. Let $x$ and $y$ be the representative elements of two different cosets of $R / \mathfrak{m}$. Since $R$ is a finite local ring, $R\setminus \mathfrak{m}=U(R)$. Therefore $x+y\in U(R)$,  implying any two vertices from different cosets of $R / \mathfrak{m}$ are always adjacent in $G(R)$. Thus $G(R)$ is a complete 4-partite graph. We now claim that $va(G(R))\geq 3$. Suppose, on the contrary that $va(G(R))=2$. Let $V_1$ and $V_2$ be a vertex-arboricity partition of $G(R)$. If $V_1$ has three representation elements from three distinct cosets of $R / \mathfrak{m}$, then they are all adjacent to each other and so $C_3$ is part of $\left\langle V_1 \right\rangle$ in $G(R)$, a contradiction. Thus both $V_1$ and $V_2$ contain elements from two distinct cosets of $R / \mathfrak{m}$. Since $R=V_1\cup V_2$, we have $|V_1|=|V_2|=\frac{|R|}{2}$. Therefore $V_1$ and $V_2$ are the two distinct cosets of $R / \mathfrak{m}$. Without loss of generality, let $V_1=\mathfrak{m}\cup 1+\mathfrak{m}$. Clearly $|\mathfrak{m}|\geq 2$. Choose $x_1,x_2\in \mathfrak{m}$ and $y_1,y_2\in 1+\mathfrak{m}$. Then $x_1$ and $x_2$ are adjacent to $y_1$ and $y_2$ in $G(R)$ and so  $C_4$ is a part of $V_1$ in $G(R)$, a contradiction. Thus the claim holds true.  
	
\noindent \textbf{Case 2:}	Suppose $n=2$. 

Assume that $2\in U(R)$. Since $\omega(G(R))\leq4$, by Proposition~\ref{clique of unit graph}, we have \break $\prod_{i=1}^{n}  \left( |R_i|-|\mathfrak{m_i}| \right)$ is either 4 or 8. Then $R\cong \Z_3\times \Z_3$ or $R\cong \Z_3\times \Z_5$.

Assume that $2 \notin U(R)$. Then $char(R_1) = 2$ with $|R_1 / \mathfrak{m}_1| = 4$, meaning $R_1 / \mathfrak{m}_1 \cong \mathbb{F}_4$. Additionally, note that $R_2 / \mathfrak{m}_2 \cong \mathbb{F}_m$, where $m \geq 3$ if $char(R_2) \neq 2$, and $m \geq 4$ if $char(R_2) = 2$. We aim to prove that $\text{va}(G(R)) \geq 3$.
By Proposition~\ref{JRandGR}, if $va(G(R / J(R))) \geq 3$, then $va(G(R)) \geq 3$. Observe that $R / J(R) \cong R_1 / \mathfrak{m}_1 \times R_2 / \mathfrak{m}_2 \cong \mathbb{F}_4 \times \mathbb{F}_m$. 
Thus, our claim is $va(G(\mathbb{F}_4 \times \mathbb{F}_m)) \geq 3$. In order to prove the claim, suppose, on the contrary, that $va(G(\F_4\times\F_m))=2$. Let $V_1$ and $V_2$ represent a vertex-arboricity partition of $G(\mathbb{F}_4 \times \mathbb{F}_m)$.

\noindent\textbf{Case 2.1:} 
Suppose $m=3$. Take $\F_4=\{0,1,a,a^2\}$ and $\F_3\cong \mathbb{Z}_3=\{\bar{0},\bar{1},\bar{2}\}$.  
Consider the subgraph $H$ of $G(\F_4\times\F_3)$ given in Figure~\ref{figF4F3}. 
Since $va(G(\F_4\times\F_3))=2$, we have the following three cases to be considered. 

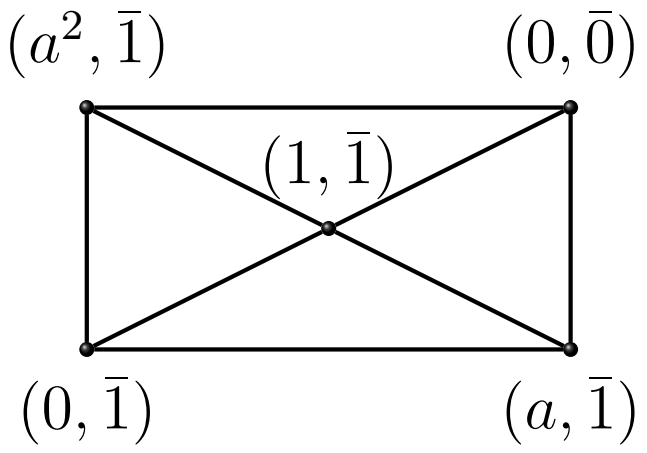
\begin{figure}[h!] 
\centering
\subfloat{
\begin{tikzpicture}[scale=.8]
\SetGraphUnit{5}
\GraphInit[vstyle=Normal]
\renewcommand*{\VertexInterMinSize}{8pt}
\tikzstyle{VertexStyle}=[shape = circle,shading = ball,ball color=black,minimum size =0.1pt,inner sep=1pt]
\Vertex[empty=false, NoLabel=false, LabelOut, L=k, Ldist=0cm,Lpos=90,L=$ {({a^2},\bar{1})}$,x=-2, y= 2]{1}
\Vertex[empty=false, NoLabel=false, LabelOut, L=k, Ldist=0cm,Lpos=90,L=$ {(0,\bar{0})}$,x=2, y= 2]{2}
\Vertex[empty=false, NoLabel=false, LabelOut, L=k, Ldist=0cm,Lpos=90,L=$ {(1,\bar{1})}$,x=0, y= 1]{3}
\Vertex[empty=false, NoLabel=false, LabelOut, L=k, Ldist=0cm,Lpos=-90,L=$ {(0,\bar{1})}$,x=-2, y= 0]{4}
\Vertex[empty=false, NoLabel=false, LabelOut, L=k, Ldist=0cm,Lpos=-90,L=$ {(a,\bar{1})}$,x=2, y=0]{5}
\Edges(2,1,3,2,5,4,3,5)
\Edges(1,4)

\end{tikzpicture}}
\caption{The subgraph $H$ of $G(\F_4\times\F_3)$ } \label{figF4F3}
\end{figure}
\noindent\textbf{Case 2.1.1:} 
Suppose \(\{(0,\bar{1}), (1,\bar{1}), (0,\bar{0})\} \subseteq V_1\) and \(\{(a^2,\bar{1}), (a,\bar{1})\} \subseteq V_2\). The vertices \((a,\bar{0})\) and \((a^2,\bar{0})\) form a triangle together with the vertices \(\{(0,\bar{1}), (1,\bar{1})\} \subset V_1\) in \(G(\mathbb{F}_4 \times \mathbb{F}_3)\). Consequently, \(\{(a,\bar{0}), (a^2,\bar{0})\} \subseteq V_2\).
Additionally, the vertex \((1,\bar{0})\) forms a triangle with the vertices \(\{(a^2,\bar{1}), (a,\bar{1})\} \subset V_2\) in \(G(\mathbb{F}_4 \times \mathbb{F}_3)\), implying \((1,\bar{0}) \in V_1\). Moreover, the vertices \(\{(a,\bar{2}), (1,\bar{0}), (0,\bar{1}), (1,\bar{1}), (0,\bar{0})\}\) form a cycle in \(G(\mathbb{F}_4 \times \mathbb{F}_3)\), which means \((a,\bar{2}) \in V_2\). Furthermore, the vertices \(\{(a^2,\bar{2}), (a,\bar{0}), (a^2,\bar{1}), (a,\bar{1}), (a^2,\bar{0}),\break(a,\bar{2})\}\) form a cycle in \(G(\mathbb{F}_4 \times \mathbb{F}_3)\). Thus (\(a^2,\bar{2}) \in V_1\).
However, the vertices \(\{(a^2,\bar{2}), \break (1,\bar{0}), (0,\bar{1}), (1,\bar{1}), (0,\bar{0}), (1,\bar{2})\}\) form a cycle entirely within \(V_1\), leading to a contradiction.
    
\noindent\textbf{Case 2.1.2:} 
Suppose \(\{(0,\bar{1}), (a^2,\bar{1}), (0,\bar{0})\} \subseteq V_1\) and \(\{(1,\bar{1}), (a,\bar{1})\} \subseteq V_2\). The vertex \((a^2,\bar{0}) \in V_1\) because it forms a triangle with vertices in \(V_2\). The vertices \((a,\bar{2})\) and \((1,\bar{2})\) form a cycle with \(\{(a^2,\bar{0}), (0,\bar{1}), (a^2,\bar{1}), (0,\bar{0})\}\) in \(G(\mathbb{F}_4 \times \mathbb{F}_3)\) respectively, implying \((a,\bar{2}), (1,\bar{2}) \in V_2\). The vertices \((1,\bar{0})\) and \((a,\bar{0})\) form a triangle together with the vertices \(\{(0,\bar{1}), (a^2,\bar{1})\} \subset V_1\) in \(G(\mathbb{F}_4 \times \mathbb{F}_3)\). Consequently, \(\{(1,\bar{0}), (a,\bar{0})\} \subseteq V_2\).
However, the vertices \(\{(1,\bar{1}), (a,\bar{1}), (1,\bar{0}), (a,\bar{2}), (1,\bar{2}), (a,\bar{0})\}\) form a cycle entirely within \(V_2\), leading to a contradiction.
      
\noindent\textbf{Case 2.1.3:} 
Suppose \(\{(0,\bar{1}), (a,\bar{1}), (0,\bar{0})\} \subseteq V_1\) and \(\{(1,\bar{1}), (a^2,\bar{1})\} \subseteq V_2\). This implies \((a^2,\bar{0}), (1,\bar{0}) \in V_2\).
The vertices \((a^2,\bar{2})\) and \((1,\bar{2})\) form a cycle together with the vertices \(\{(a,\bar{0}), (0,\bar{1}), (a,\bar{1}), (0,\bar{0})\}\) in \(V_1\) in \(G(\mathbb{F}_4 \times \mathbb{F}_3)\). Consequently, \(\{(a^2,\bar{2}), (1,\bar{2})\} \subseteq V_2\).
However, the vertices \(\{(1,\bar{1}), (a^2,\bar{1}), (1,\bar{0}), (a^2,\bar{2}), (1,\bar{2}), (a^2,\bar{0})\}\) form a cycle entirely within \(V_2\), resulting in a contradiction.
      
\noindent\textbf{Case 2.2:} 
Assume that $m\geq 4$.  
Let $\F_4=\{0_{\F_4},1_{\F_4},a,a^2\}$ and $\F_m=\{0_{\F_m},1_{\F_m},b, \break b^2,\ldots,b^{m-2}\}$.
Since $\F_m$ is a field with $m\geq 4$, there exists $y_1,y_2\in \F_m\setminus \{0_{\F_m}\}$ such that $y_1\neq y_2$ and $y_1+y_2\neq 0$.

\noindent\textbf{Case 2.2.1:} Suppose either $2y_1\neq 0$ or $2y_2\neq 0$. Without loss of generality, let $2y_1\neq 0$. Clearly the subgraph induced by $A:=\{(0,y_1),(1,y_1),(a,y_1),(a^2,y_1)\}$ forms $K_4$ in $G(\F_4\times\F_m)$. Since $V_1$ and $V_2$ are the vertex-arboricity partitions of $G(\F_4\times\F_m)$, exactly two vertices from $A$ are in $V_1$ and the other two vertices of $A$ are in $V_2$, say $(x_1,y_1),(x_2,y_1) \in V_1\cap A$ and $(x_3,y_1),(x_4,y_1) \in V_2\cap A$ where $x_i$'s, $1\leq i\leq 4$, are distinct elements in $\F_4$. 
Clearly the vertices $(x_1,0)$ and $(x_2,0)$ are adjacent to both $(x_3,y_1)$ and $(x_4,y_1)$, and $(x_3,0)$ and $(x_4,0)$ are adjacent to both $(x_1,y_1)$ and $(x_2,y_1)$ in $G(\F_4\times\F_m)$. Since $\left\langle V_1 \right\rangle$ and $\left\langle V_2\right\rangle$ are acyclic in $G(\F_4\times\F_m)$, we have $(x_1,0),(x_2,0)\in V_1$ and $(x_3,0),(x_4,0)\in V_2$. Note that $(x_1,y_2) \in V(G(\F_4\times\F_m))$. If $(x_1,y_2)\in V_1$, then the vertices $\{(x_1,y_1),(x_2,y_1),(x_1,y_2),(x_2,0)\}$ form a cycle in $V_1$ and if $(x_1,y_2)\in V_2$, then $\{(x_4,y_1),(x_3,y_1),(x_4,0),(x_1,y_2),(x_3,0)\}$ form a cycle in $V_2$, a contradiction. 

\noindent\textbf{Case 2.2.2:} Suppose $2y_1=0$ and $2y_2=0$. Since $y_1,y_2\in \F_m\setminus \{0_{\F_m}\}$ with $y_1+y_2\neq 0$, $2=0$. That is $char(R_2)=2$ and so $m\geq 4$. Clearly $\left\langle \{(0_{\F_4},0_{\F_m}),(1_{\F_4},1_{\F_m}),(a,b),(a^2,b^2)\} \right\rangle$ is $K_4$ in $G(\F_4\times\F_m)$. Further, in $G(\F_4\times\F_m)$, $(0,1)$ is adjacent to $(a,b),(a^2,b^2),(a,b^2)$ and $(a^2,b)$; $(a,b^2)$ is adjacent to $(0,0)$; and $(a^2,b)$ is adjacent to $(1,1)$. Therefore $K_5$ is a subdivision subgraph of $G(\F_4\times\F_m)$, refer to Figure~\ref{figK5}. The fact that the vertex-arboricity of any subdivision subgraph of a graph $G$ is less than or equal to that of $G$ together with $va(K_5)=3$, implies that $va(G(\F_4\times\F_m))\geq 3$. Therefore, the claim holds true, that is, $va(G(\F_4\times\F_m))\geq 3$.  

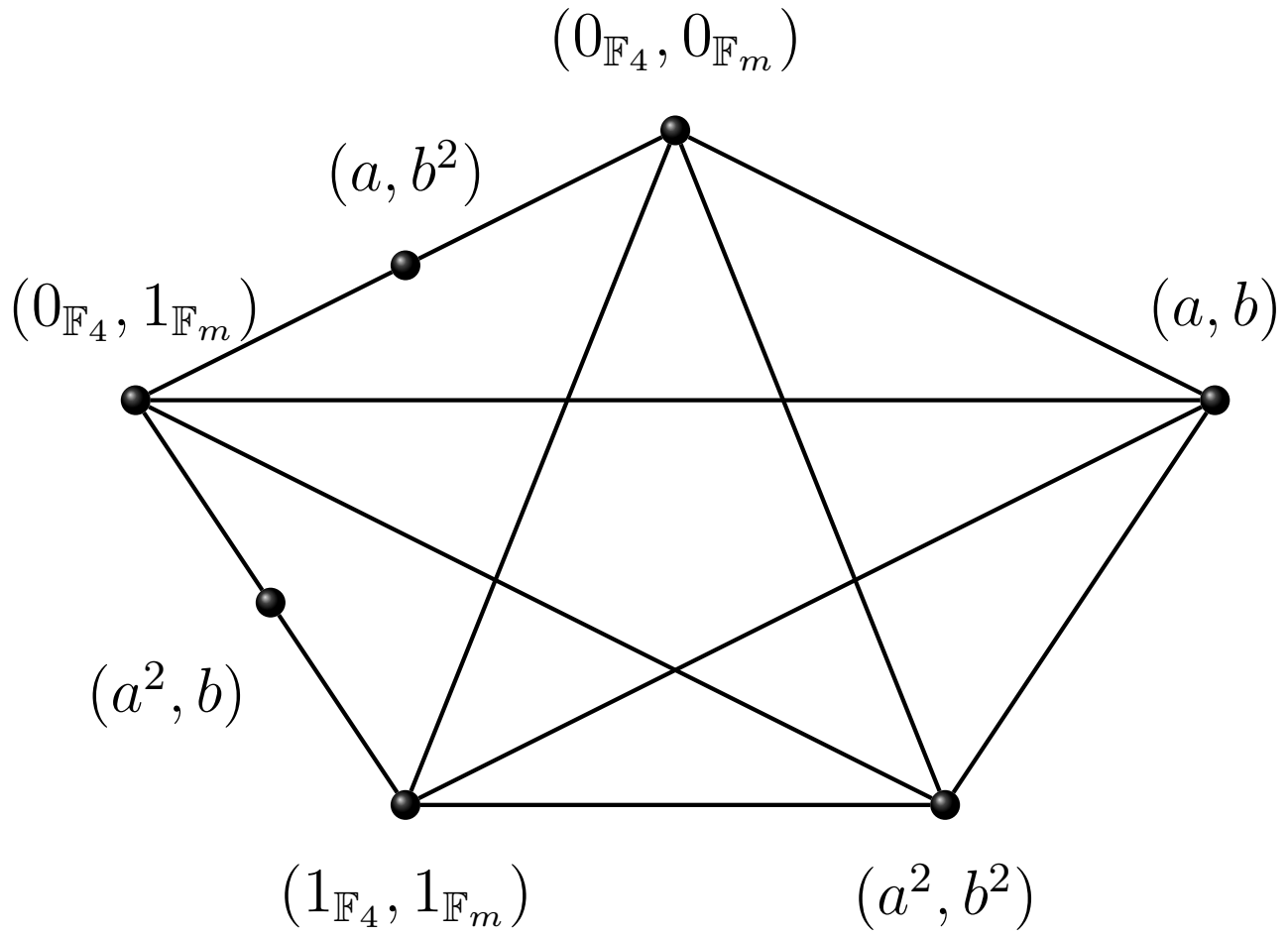
\begin{figure}[h!] 
\centering
\subfloat{
\begin{tikzpicture}[scale=.9]
\SetGraphUnit{5}
\GraphInit[vstyle=Normal]
\renewcommand*{\VertexInterMinSize}{8pt}
\tikzstyle{VertexStyle}=[shape = circle,shading = ball,ball color=black,minimum size =0.35pt,inner sep=2pt]
\Vertex[empty=false, NoLabel=false, LabelOut, L=k, Ldist=0.15cm,Lpos=92.2,L=$ {(0_{\F_4},1_{\F_m})}$,x=-4, y= 3]{1}
\Vertex[empty=false, NoLabel=false, LabelOut, L=k, Ldist=0.15cm,Lpos=90,L=$ {(a,b)}$,x=4, y= 3]{2}
\Vertex[empty=false, NoLabel=false, LabelOut, L=k, Ldist=0.15cm,Lpos=90,L=$ {(0_{\F_4},0_{\F_m})}$,x=0, y= 5]{3}
\Vertex[empty=false, NoLabel=false, LabelOut, L=k, Ldist=0.15cm,Lpos=-90,L=$ {(1_{\F_4},1_{\F_m})}$,x=-2, y= 0]{4}
\Vertex[empty=false, NoLabel=false, LabelOut, L=k, Ldist=0.15cm,Lpos=-90,L=$ {(a^2,b^2)}$,x=2, y=0]{5}
\Vertex[empty=false, NoLabel=false, LabelOut, L=k, Ldist=0.15cm,Lpos=-94,L=$ {(a^2,b)}$,x=-3, y=1.5]{6}
\Vertex[empty=false, NoLabel=false, LabelOut, L=k, Ldist=0.15cm,Lpos=90,L=$ {(a,b^2)}$,x=-2, y=4]{7}
\Edges(4,6,1,7,3,2,5,4,2,1,5,3,4)
\end{tikzpicture}}
\caption{$K_5$ as a subdivision subgraph of $G(\F_4\times\F_m)$} \label{figK5}
\end{figure}

Thus $va(G(R_1 / \mathfrak{m}_1\times R_2 / \mathfrak{m}_2))\geq 3$. That is $va(G(R/J(R)))\geq 3.$ Now by \cite[Lemma 2.7]{Ashrafi+Maimani+Pournaki+Yassemi}, $G(R/J(R))$ is isomorphic to a subgraph of $G(R)$. Hence $va(G(R))\geq 3$. 

Therefore, in this case, $$R\cong \Z_3\times \Z_3 \text{ or } \Z_3\times \Z_5.$$ 

\noindent \textbf{Case 3:}	Suppose $n\geq 3$. 

Assume that $2\in U(R)$. Apply $\omega(G(R))\leq4$ in Proposition~\ref{clique of unit graph}, we get \break $\prod_{i=1}^{n}  \left( |R_i|-|\mathfrak{m_i}| \right)=8$. If $n=3$, then  $R\cong \Z_3\times \Z_3\times \Z_3$. If $n\geq 4$, then $n=4$ with $|R_i|-|\mathfrak{m}_i|=2$ for all $1\leq i\leq 4$. That is $|R/\mathfrak{m}|=2$, a contradiction.

Assume that $2\notin U(R)$. Let $|R_1 / \mathfrak{m}_1|\leq |R_2 / \mathfrak{m}_2|\leq \ldots \leq |R_n / \mathfrak{m}_n|$. 
Then $char(R_1)=2$ with $|R_1 / \mathfrak{m}_1|=4$. That is $R_1 / \mathfrak{m}_1\cong \F_4$. Also note that $R_i / \mathfrak{m}_i\cong \F_{m_i}$, for $2\leq i\leq n$, where $m_i\geq 3$ if $char(R_i)\neq 2$ and $m_i\geq 4$ if $char(R_i)=2$. 
Let $\F_4=\{0_{\F_4},1_{\F_4},a,a^2\}$.

If there exists \(j \in \{2, \ldots, n\}\) such that \(char(R_j) \neq 2\), then 
\[
G(\mathbb{F}_1 \times \cdots \times \mathbb{F}_{j-1} \times \{1\} \times \mathbb{F}_{j+1} \times \cdots \times \mathbb{F}_n) \cong G(\mathbb{F}_1 \times \cdots \times \mathbb{F}_{j-1} \times \mathbb{F}_{j+1} \times \cdots \times \mathbb{F}_n).
\]
Therefore, \(G(\mathbb{F}_1 \times \cdots \times \mathbb{F}_{j-1} \times \mathbb{F}_{j+1} \times \cdots \times \mathbb{F}_n)\) is a subgraph of \(G(\mathbb{F}_1 \times \cdots \times \mathbb{F}_n)\). By Case 2, it follows that \(va(G(R)) \geq 3\).  

Suppose \(\operatorname{char}(R_i) = 2\) for all \(2 \leq i \leq n\). Observe that \(\{x\} \times \mathbb{F}_2 \times \cdots \times \mathbb{F}_n\) forms an independent set in \(G(\mathbb{F}_1 \times \cdots \times \mathbb{F}_n)\) for every \(x \in \mathbb{F}_4\). Consequently, \(G(\mathbb{F}_1 \times \cdots \times \mathbb{F}_{n-1})\) is a 4-partite graph. 
Choose \(z_1, z_2 \in \mathbb{F}_n\). The sets 
\[
\{0_{\mathbb{F}_1}\} \times \mathbb{F}_2 \times \cdots \times \mathbb{F}_{n-1} \times \{0_{\mathbb{F}_n}\}, 
\{1_{\mathbb{F}_1}\} \times \mathbb{F}_2 \times \cdots \times \mathbb{F}_{n-1} \times \{1_{\mathbb{F}_n}\}, 
\]
\[
\{a\} \times \mathbb{F}_2 \times \cdots \times \mathbb{F}_{n-1} \times \{z_1\}, 
\text{ and } \{a^2\} \times \mathbb{F}_2 \times \cdots \times \mathbb{F}_{n-1} \times \{z_2\}
\]
are independent sets in \(G(\mathbb{F}_1 \times \cdots \times \mathbb{F}_n)\). Furthermore, every edge in \(G(\mathbb{F}_1 \times \cdots \times \mathbb{F}_{n-1})\) is also an edge in \(G(\mathbb{F}_1 \times \cdots \times \mathbb{F}_{n-1} \times Z)\), where \(Z = \{0_{\mathbb{F}_n}, 1_{\mathbb{F}_n}, z_1, z_2\}\). 
Thus, \(G(\mathbb{F}_1 \times \cdots \times \mathbb{F}_{n-1})\) is a subgraph of \(G(\mathbb{F}_1 \times \cdots \times \mathbb{F}_n)\). By Case 2, it follows that \(va(G(R)) \geq 3\).

Hence, in this case, \[R\cong \Z_3\times \Z_3 \times \Z_3.\] 
\end{proof}

Now let us compute the vertex-arboricity of the unit graph of rings in $\mathcal{R}$ as a series of lemmas. It is worth to note that $2\leq va(G(R))\leq 4$ whenever $R\in \mathcal{R}$. 
\begin{lemma}\label{7}
For the ring $\Z_7$, $va(G(\Z_7))=3$.
\end{lemma}
\begin{proof}
Consider the partition $V_1=\{0, 1, 6\rbrace$, $V_2=\{2, 3, 4\rbrace$ and $V_3=\{5\rbrace$ of $V(G(\Z_7))$. It is clear that the subgraph of $G(\Z_7)$ induced by the sets $V_1$ or $V_2$ or $V_3$ is acyclic in $G(\Z_7)$. Therefore $va(G(\Z_7))\leq 3$.

Next, we are going to show that $va(G(\Z_7))\neq 2$. 
Suppose $va(G(\Z_7))=2$. Let $V_1$ and $V_2$ be a vertex-arboricity partition of $V(G(\Z_7))$. Without loss of generality, assume that $0\in V_1$. If $|V_1|\geq 4$, then there exists $0\neq a\in V_1$ and $b\in V_1\setminus\{0, a, -a\}$. So the subgraph of $G(\Z_7)$ induced by the vertices $0$, $a$ and $b$ forms a triangle in $V_1$, a contradiction. Thus  $|V_1|\leq 3$. This implies that the set $V_2$ has at least four vertices and each of these vertices has degree at least two in $\left\langle V_2\right\rangle$ in $G(\Z_7)$, a contradiction to $\left\langle V_2\right\rangle$ is a forest. Hence, by Theorem~\ref{forest in unit graph}, $va(G(\Z_7))=3$.
\end{proof}

\begin{lemma}\label{9}
If $R\cong\Z_9$ or $\Z_3[x]/(x^2)$, then $va(G(R))=3$.
\end{lemma}
\begin{proof}
Clearly the subgraph induced by $V_1=\{0, 1, 2\},  V_2=\{3, 4, 5\}$ and $V_3=\{6, 7, 8\}$ forms acyclic subgraphs of $V(G(\Z_9))$ and so $va(G(\Z_9))\leq 3$.     
Now, by Theorem~\ref{forest in unit graph}, $va(G(\Z_9))$ is either 2 or 3.
Suppose that $va(G(\Z_9))=2$. Let $A=\{0, 3, 6\}$, $B=\{1, 4, 7\}$ and $C=\{2, 5, 8\}$ be the subsets of $V(G(\Z_9))$, and let $V_1$ and $V_2$ be the vertex-arboricity partition of $V(G(\Z_9))$. Since the induced subgraphs $\left\langle B\right\rangle$ and $\left\langle C \right\rangle$ of $V(G(\Z_9))$ are isomorphic to $K_3$, we have each of the sets $V_1$ and $V_2$ with at most two vertices of the sets $B$ and $C$. Also, one of the sets $V_1$ or $V_2$ has at least two vertices of the set $A$, say $V_1$. Let $\{0, 3\}\subseteq V_1$, $a\in B\cap V_1$ and $b\in C\cap V_1$. Now the subgraph of $G(\Z_9)$ induced by the vertices $0$, $3$, $a$ and $b$ forms a cycle of length four in $V_1$ which is a contradiction. Hence $va(G(\Z_9))=3$.
It is clear to see that $G(\Z_9)\cong G(\Z_3[x]/(x^2))$ and so $va(G(\Z_9))=va(G(\Z_3[x]/(x^2)))=3$, as required.
\end{proof}

\begin{lemma}\label{3*5}
For the ring $\Z_3\times \Z_5$, $va(G(\Z_3\times \Z_5))=3$.
\end{lemma}
\begin{proof}
Consider the partition $V_1=\{(0, 1), (1, 1), (2, 1), (0, 4), (1, 4), (2, 4)\}$, $V_2=\{(0, 2), \break (1, 2), (2, 2), (0, 3), (1, 3), (2, 3)\}$ and $V_3=\{(0, 0), (1, 0), (2, 0)\}$ of $V(G(\Z_3\times \Z_5))$. It is easy to check that the subgraph induced by the sets $V_1$, $V_2$ and $V_3$ of $G(\Z_3\times \Z_5)$ are acyclic. Thus $va(G(\Z_3\times \Z_5))\in \{2,3\}$.

Suppose that $va(G(\Z_3\times \Z_5))=2$. Let $V_1$ and $V_2$ be the vertex-arboricity partitions of $V(G(\Z_3\times \Z_5))$. 

\begin{figure}[h!] 
\centering
\subfloat{
\begin{tikzpicture}[scale=.9]
\SetGraphUnit{5}
\GraphInit[vstyle=Normal]
\renewcommand*{\VertexInterMinSize}{8pt}
\tikzstyle{VertexStyle}=[shape = circle,shading = ball,ball color=black,minimum size =0.35pt,inner sep=2pt]
\Vertex[empty=false, NoLabel=false, LabelOut, L=k, Ldist=0.1cm,Lpos=90,L=$ {(2,1)}$,x=-2, y= 2]{1}
\Vertex[empty=false, NoLabel=false, LabelOut, L=k, Ldist=0.1cm,Lpos=90,L=$ {(2,2)}$,x=2, y= 2]{2}
\Vertex[empty=false, NoLabel=false, LabelOut, L=k, Ldist=0.1cm,Lpos=90,L=$ {(2,0)}$,x=0, y= 1]{3}
\Vertex[empty=false, NoLabel=false, LabelOut, L=k, Ldist=0.1cm,Lpos=-90,L=$ {(2,3)}$,x=-2, y= 0]{4}
\Vertex[empty=false, NoLabel=false, LabelOut, L=k, Ldist=0.1cm,Lpos=-90,L=$ {(2,4)}$,x=2, y=0]{5}
\Vertex[empty=false, NoLabel=false, LabelOut, L=k, Ldist=0.1cm,Lpos=90,L=$ {(0,1)}$,x=-4, y=1]{6}
\Vertex[empty=false, NoLabel=false, LabelOut, L=k, Ldist=0.1cm,Lpos=90,L=$ {(0,2)}$,x=4, y=1]{7}
\Edges(1,3,2,1)
\Edges(1,4,3,5,2)
\Edges(4,5)
\Edges(1,6,4)
\Edges(2,7,5)
\end{tikzpicture}}
\caption{The subgraph $H$ of $G(\Z_3\times \Z_5)$} \label{Hz3z5}
\end{figure}
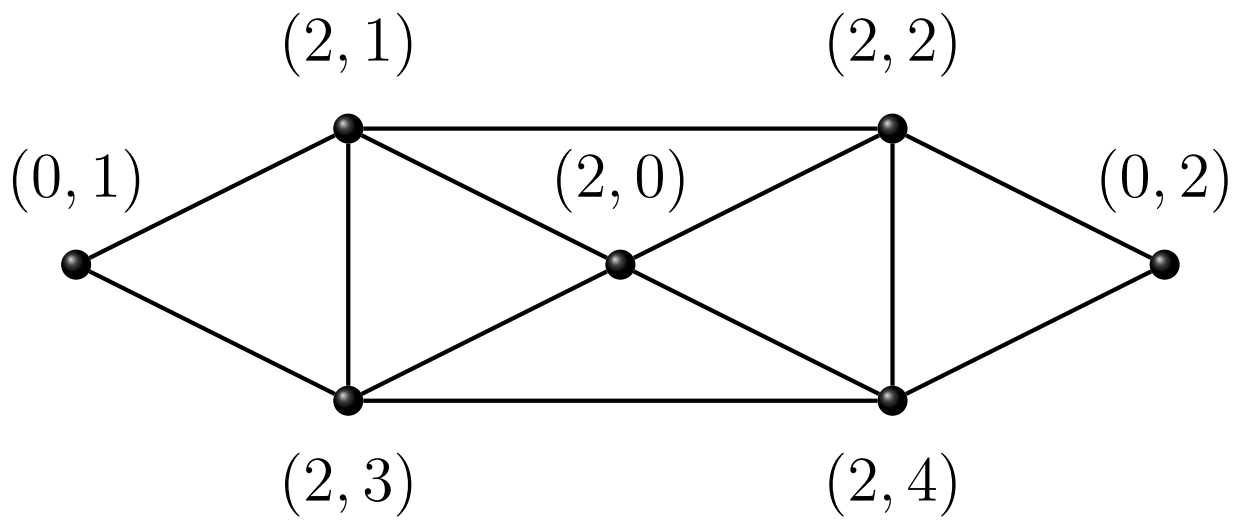

Let us consider the subgraph $H$ of $G(\Z_3\times \Z_5)$ given in Figure~\ref{Hz3z5}. 
First we will compute all the vertex-arboricity partitions of the graph $H$. Clearly $\{(2, 0), (2, 2), (2, 3)\}$ and $\{(0, 1), (0, 2), (2, 1), (2, 4)\}$ are the vertex-arboricity partition of the graph $H$ and so $va(H)=2$. Let $V_1^\prime$ and $V_2^\prime$ be a vertex-arboricity partition of the graph $H$.  
Note that any five vertices from $H$ form a cycle. Therefore $|V_1^\prime|\leq 4$ and $|V_2^\prime|\leq 4$. Since $V(H)=V_1^\prime \cup V_2^\prime$, say $|V_1^\prime|=3$ and $|V_2^\prime|=4$. Now the two 2-degree vertices $(0,1)$ and $(0,2)$ must be in $V_2^\prime$. Thus $V_2^\prime=\{(0, 1), (0, 2), (2, 1), (2, 4)\}$ or $V_2^\prime=\{(0, 1), (0, 2), (2, 2), (2, 3)\}$. Hence the vertex-arboricity partition of $H$ is either $\{(2, 0), (2, 2), (2, 3)\}$ and $\{(0, 1), (0, 2), (2, 1), (2, 4)\}$ or $\{(2, 0), (2, 1), (2, 4)\}$ and $\{(0, 1), (0, 2), (2, 2), (2, 3)\}$.   
Since $va(G(\Z_3\times \Z_5))=2$, two cases are to be considered. 

\noindent \textbf{Case 1:} Suppose $\{(2, 0), (2, 2), (2, 3)\} \subseteq  V_1$ and $\{(0, 1), (0, 2), (2, 1), (2, 4)\} \subseteq V_2$. 
Now, by considering the vertex $(0, 3)$ of $V(G(\Z_3\times \Z_5))$, we can check that, the subgraph of $G(\Z_3\times \Z_5)$ induced by the vertices $(0, 3)$, $(2, 0)$ and $(2, 3)$ forms a triangle in $G(\Z_3\times \Z_5)$ and the subgraph induced by the vertices $(0, 3)$, $(2, 1)$, $(0, 2)$ and $(2, 4)$ forms a cycle of length 4 in $G(\Z_3\times \Z_5)$, a contradiction in both cases.

\noindent \textbf{Case 2:} Suppose $\{(2, 0), (2, 1), (2, 4)\} \subseteq V_1$ and $\{(0, 1), (0, 2), (2, 2), (2, 3)\} \subseteq V_2$. 
We consider the vertex $(0, 4)$ of $V(G(\Z_3\times \Z_5))$. Similar to Case 1, $V_1\cup \{(0, 4)\}$ and $V_2\cup \{(0, 4)\}$ forms a cycle of length 3 and 4 in $G(\Z_3\times \Z_5)$, respectively. 

Hence $va(G(\Z_3\times \Z_5))=3$. 
\end{proof}

\begin{lemma}\label{3*3*3}
For the ring $\Z_3\times \Z_3\times \Z_3$, $va(G(\Z_3\times \Z_3\times \Z_3))=3$.
\end{lemma}
\begin{proof}
Consider the partition \\ $V_1=\{ (0,0,0), (1,1,1), (1,0,1), (1,2,0), (0,0,2), (2,1,0), (2,2,1), (1,0,2), (2,0,0) \}$,\\ $V_2 =
 	  \{ (0,1,0), (2,1,1), (2,2,2), (2,2,0), (0,0,1), (1,0,0), (1,1,0), (0,2,0), (0,1,2) \} $ and $V_3= \{(0,1,1), (2,0,1), (0,2,1), (1,2,1), (2,1,2), (2,0,2), (0,2,2), (1,2,2), (1,1,2)\}$ of $V(G(\mathbb{Z}_3\times \mathbb{Z}_3\times \mathbb{Z}_3))$. 
 	  Clearly the subgraph induced by $V_1,V_2$ and $V_3$ is a forest in $G(\mathbb{Z}_3\times \mathbb{Z}_3\times \mathbb{Z}_3)$ and so $va(G(\mathbb{Z}_3\times \mathbb{Z}_3\times \mathbb{Z}_3))\leq 3$.

We show that $va(G(\Z_3\times \Z_3\times \Z_3))\neq 2$. In order to do this, suppose, on the contrary, that $va(G(\Z_3\times \Z_3\times \Z_3))=2$. Let $V_1$ and $V_2$ be a vertex-arboricity  partition of $V(G(\Z_3\times \Z_3\times \Z_3))$. Since the subgraph induced by $V_k$, $1\leq k\leq 2$, in $G(\Z_3\times \Z_3\times \Z_3)$ is acyclic, each of the $V_k$ sets has at least two vertices with degree at most one in $\left\langle V_k\right\rangle$. Let $0\neq x\in V_1$ with $deg_{\left\langle V_1\right\rangle}(x)\leq 1$. Now, we consider the following three cases.

\noindent\textbf{Case 1:} Suppose $x\in \{(0, 0, i), (0, i, 0), (i, 0, 0) : i\in \{1, 2\}\}$. With no loss of generality, let $x=(0, 0, i)$ where $i\in \{1, 2\}$. Consider the matching $M=\{\{(i, i, i), (i, i, 0)\}, \break \{(j, j, i), (j, j, 0)\}, \{(i, j, i), (i, j, 0)\}, \{(j, i, i), (j, i, 0)\} \}$, where $j\in \{1, 2\}\setminus \{i\}$, of $G(\Z_3\times \Z_3\times \Z_3)$. Note that $x$ is adjacent to all the vertices in $M$. 
Since $deg_{\left\langle V_1\right\rangle}(x)\leq 1$, all the vertices of $M$ except one should be a part of $V_2$. 
Let $A=\{(0, j, i), (j, 0, i), (i, 0, i), (0, i, i)\}$. Then $\left\langle A \cup M \right\rangle$ in $G(\Z_3\times \Z_3\times \Z_3)$ has two distinct triangles. Therefore $A\subseteq V_1$. But, the vertices $\{(0, j, i), (j, 0, i), (0, i, i), (i, 0, i)\}$ in $V_1$ form a cycle, a contradiction.

\noindent\textbf{Case 2:}  Suppose $x\in \{(0, i, j), (i, 0, j), (i, j, 0) : i, j\in \{1, 2\}\}$.
Choose $x=(0, i^\prime, j^\prime)$ where $i^\prime\neq j^\prime$. Notice that the neighborhood set of $x$ contains two disjoint triangles of the forms $\{(i^\prime, 0, j^\prime), (i^\prime, i^\prime, 0), (i^\prime, i^\prime, j^\prime)\}$ and $\{(j^\prime, 0, j^\prime), (j^\prime, i^\prime, 0), (j^\prime, i^\prime, j^\prime)\}$ in $G(\Z_3\times \Z_3\times \Z_3)$. Since $deg_{\left\langle V_1\right\rangle}(x)\leq 1$, at least one of these triangles must be in $V_2$, a contradiction.
Now choose $x=(0,i^\prime,i^\prime)$. Then the neighborhood set of $x$ contains two disjoint triangles of the form $\{(j^\prime,i^\prime,0),(j^\prime,i^\prime,i^\prime), (j^\prime,0,i^\prime)\}$ and $\{(i^\prime,0,i^\prime),(i^\prime,i^\prime,i^\prime), (i^\prime,i^\prime,0)\}$ where $j^\prime\in \{1,2\}\setminus \{i^\prime\}$. Since $deg_{\left\langle V_1\right\rangle}(x)\leq 1$, at least one of these triangles must be in $V_2$, a contradiction. 

\noindent\textbf{Case 3:} Suppose $x\in \{(i, j, k) : i, j, k\in \{1, 2\}\}$. 

\noindent\textbf{Case 3.1:} Assume that $x \in \{(i, j, k) : i, j, k\in \{1, 2\}\} \setminus \{(1,1,1),(2,2,2)\}$. 
Without loss of generality, let $x =( i, i,j)$ where $i\neq j$. Then the vertices $B:=\{(i, i, 0) , (0, i,j), \break (i, 0,j)\}$ from the neighborhood set of $x$ form a triangle in $G(\Z_3\times \Z_3\times \Z_3)$. Therefore exactly one vertex of $B$ is in $V_1$ and the remaining two vertices of $B$ are in $V_2$. 
There are two cases to be considered: either $(i, i, 0)\in V_1$ or any one of the vertices from $\{(0, i,j) , (i, 0,j)\}$ is in $V_1$. 

At this junction, note that $deg_{\left\langle V_1\right\rangle}(x)=1$ and all the vertices in the neighborhood set $N_G(x)=\{(0,0,0),(i,0,0),(0,i,0),(0,0,j),(i,i,0),(0,i,j),(i,0,j)\}$ except one are in $V_2$. 

\noindent\textbf{Case 3.1.1:} Suppose that $(i, i, 0) \in V_1$. That is $\{(i,i,j), (i, i, 0  )\} \subseteq V_1$ and \break  $\{(0,0,0),(i,0,0),(0,i,0),(0,0,j),(0,i,j),(i,0,j)\}\subseteq V_2$. 
Since the vertices in $C:=\{(j, 0,j) , (j,j, 0) , (0,j,j), (j,j,j)\}$ induce a complete graph in $G(\Z_3\times \Z_3\times \Z_3)$, we have exactly two vertices of $C$ in $V_1$ and the other two in $V_2$.  
If $(0,j,j) \in V_2$, then the vertices $ (i, 0,j) , (0,j,j) ,( i, 0,0)$ and $( 0, i,j )$ induce a cycle in $\left\langle V_2\right\rangle$. Similarly, if $(j, 0,j) \in V_2$, then the vertices  $(0,i, 0 ),( j, 0,j) , (0, i,j) $ and $ (i, 0,j )$ induce a cycle in $\left\langle V_2\right\rangle$. Therefore $(j,j, 0), (j,j,j)\in V_2$. But the vertices $(j,j,j),(j,j,0)$ and $ (0,0,j)$ induces a triangle in $\left\langle V_2 \right\rangle$, a contradiction.

\noindent\textbf{Case 3.1.2:} Suppose that $(0,i,j)\in V_1$ or $(i,0,j) \in V_1$. 
  Without loss of generality, choose $(0,i,j)\in V_1$. So $\{(i,i,j),(0,i,j)\} \subseteq V_1$ and $\{ (0,0,0) ,( i,0,0 ),(0,i,0), (0,0,j), \break (i,0,j), (i,i,0)\} \subseteq V_2 $. Since the vertices $\{(j,i,j),(0,i,0),(i,0,j),(i,i,0),(0,0,j)\}$ form a cycle in $G(\Z_3\times \Z_3\times \Z_3)$, we have $(j,i,j) \in V_1$. Also the vertices $\{(j, i,j), (0,i,j), \break (j,0,j)\}$ form a triangle in $G(\Z_3\times \Z_3\times \Z_3)$ and so $(j,0,j) \in V_2$. Now the vertices  $\{(j,i,0),(j,0,j),(0,i,0),(i,0,j),(i,i,0),(0,0,j)\}$ form a cycle in $G(\Z_3\times \Z_3\times \Z_3)$. Therefore $(j,i,0) \in V_{1}$. But the vertices $\{(0,i,j),(j,i,0),(j,i,j)\}$ form a triangle in $\left\langle V_{1} \right\rangle$, a contradiction.
  
\noindent\textbf{Case 3.2:} Assume that $x \in  \{ (1,1,1),(2,2,2)\}$. That is $x=(i, i, i)$ where $i \in \{1,2\}$. Then  
$N_{G(\Z_3\times \Z_3\times \Z_3)}(x) =\{ (0,0,0), (i, 0,0), (0,i,0), (0,0,i), (i,i,0), (0,i,i), (i,0,i) \} $. 
The three vertices $D:=\{ (i, i, 0) , (i, 0, i) , (0, i, i) \}$ of $N_{G(\Z_3\times \Z_3\times \Z_3)}(x)$ form a triangle in $G(\Z_3\times \Z_3\times \Z_3)$. So exactly one of the vertices of $D$ should belong to $V_1$. By the symmetric nature of the 3-tuple in the vertices of $D$, choose $(i, i, 0) \in V_1$. That is $ (i, i, i ),( i, i, 0 )\in V_1$ and $(0,0,0), (i,0,0), (0,i,0), (0,0,i), (0,i,i),(i,0,i) \in V_2$. 
Since the vertex $(i,i,j)$ together with the vertices $(0,i,0), (i,0,i), (0,i,i)$ and $(i,0,0)$ of $V_2$ induce a cycle in $G(\Z_3\times \Z_3\times \Z_3)$. So $(i,i,j) \in V_1$. Now $\{ (i,i,0), (i,i,j), (i,0,j) \}$ induces a triangle in $G(\Z_3\times \Z_3\times \Z_3)$ and so $(i,0,j) \in  V_2$. Now $(i,j,0)$ together with vertices $(i,0,i), (0,i,0)$ and $(i,0,j)$ of $V_2$, and also $(i,j,i)$ together with vertices $(i,0,0), (0,i,i)$ and $(i,0,i)$ of $V_2$ induce cycles. Therefore $(i,j,0), (i,j,i) \in V_1$. Further $\{ (i,j,i), (i,j,0), (0,j,i) \}$ forms a triangle in $G(\Z_3\times \Z_3\times \Z_3)$ and so $(0,j,i) \in V_2$. That $ (0,0,0), (i,0,0), (0,i,0), (0,0,i), (0,i,i), (i,0,i), (i,0,j), (0,j,i) \in V_2$. Moreover $(0,j,0)$ induces a cycle with the vertices $(i,0,i), (0,i,0)$ and $ (i,0,j)$ of $V_2$. So $(0,j,0)\in  V_1$. This implies that  $(i,i,i), (i,i,0 ), (i,i,j ), (i,j,0), ( i,j,i), (0,j,0) \in V_1$. Furthermore $(i,j,j) $ together with the vertices $(i,0,0), (0,i,i), (i,0,i), (0,i,0)$ and $(i,0,j)$ of $V_2$ induce a cycle in $G(\Z_3\times \Z_3\times \Z_3)$. Thus $(i,j,j) \in V_1$. But the vertices $\{(i,j,j),(0,j,0), (i,j,i),(i,j,0)\}$ induce a cycle in of $\left\langle V_1 \right\rangle$ which is a contradiction. 

Hence $va(G(\mathbb{Z}_3\times \mathbb{Z}_3\times \mathbb{Z}_3))=3$.   
\end{proof}

Now we are in a position to prove the main result of the article. 
\begin{theorem}\label{vertex-arboricity-two |R/m|>2}
Let $R$ be a finite commutative ring and $\mathfrak{m}$ be a maximal ideal of $R$ with $|R/\mathfrak{m}|$ is minimum. Then $va(G(R))=2$ if and only if 
\begin{itemize}
\item[\rm (i).] $|R/\mathfrak{m}|=2$ and $R\not\cong \underbrace{\Z_2\times \cdots \times \Z_2}_{\ell-{\text times}}$ for any $\ell \in \Z^+$. 
\item[\rm (ii).] $R \in \{\F_4, \Z_5, \Z_3\times \Z_3\}$.
\end{itemize}
\end{theorem}
\begin{proof}
If $|R/\mathfrak{m}|=2$, then part (i) follows from Proposition~\ref{vertex-arboricity-two |R/m|=2}. 
So assume that $|R/\mathfrak{m}| \geq 3$. If $va(G(R))=2$, then by Proposition~\ref{isomorphic}, $R\in \mathcal{R}$.
Conversely, $va(G(\F_4))=2$ because $G(\F_4)=K_4$. Also, for the graph $G(\Z_5)$, $\{0,1\}$ and $\{2,3,4\}$ are the vertex-arboricity partitions and so $va(G(\Z_5))=2$.
Further $\{(0,0), (0,1), (2,0), (0,2)\}$ and $\{(1,0), (1,1), (1,2), (2,1), (2,2)\}$ are the vertex-arboricity partitions of $V(G(\Z_3\times \Z_3))$.  Therefore $va(G(\Z_3\times \Z_3))=2$. Moreover, by Lemmas~\ref{7}, \ref{9}, \ref{3*5} and \ref{3*3*3}, we have $va(G(\Z_7))=va(G(\Z_9))=va(G(\Z_3[x]/(x^2)))=va(G(\Z_3\times \F_4))=va(G(\Z_3\times \Z_5))=va(G(\Z_3\times \Z_3\times \Z_3))=3$. 
Hence $R \cong \F_4$ or $\Z_5$ or $\Z_3\times \Z_3$.
\end{proof}

We will conclude this section by discussing the vertex-arboricity of the planar unit graph of a commutative ring. Researchers have primarily focused on the vertex-arboricity of planar graphs, as discussed in references~\cite{CH12, HU12, RA08, YA07, ZH24}. It is well-established that $va(G) \leq 3$ for any planar graph $G$, as noted in~\cite{Chartrand+Kronk+Wall}. Therefore, let us revisit the characterization of the unit graph of a commutative ring in the context of planarity.

\begin{proposition}\cite[Theorem 3.16]{MA06} \label{planarGR}
Let \( R \) be a finite commutative ring. Then the unit graph \( G(R) \) is planar if and only if \( R \) is isomorphic to one of the following rings:
$$\mathbb{Z}_5, \mathbb{Z}_3 \times \mathbb{Z}_3, \underbrace{\Z_2\times \cdots \times \Z_2}_{\ell-{\text times}} \times S$$ where $\ell\geq 0$ and $S \cong \mathbb{Z}_2, \mathbb{Z}_3, \mathbb{Z}_4, \mathbb{F}_4,  \left\{ \begin{pmatrix} a & b \\ 0 & a \end{pmatrix} \mid a, b \in \mathbb{Z}_2 \right\}$.
\end{proposition}

Proposition~\ref{planarGR} together with Theorem~\ref{forest in unit graph} and Theorem~\ref{vertex-arboricity-two |R/m|>2}, gives the following result. 
\begin{corollary} \label{copa}
Let $R$ be a finite commutative ring. If $G(R)$ is a planar graph, then $va(G)\leq 2$. 
\end{corollary}

It is important to note the conjecture proposed by Raspaud et al.~\cite{RA08}, which states that \lq\lq if $G$ is a planar graph that does not contain intersecting (or adjacent) triangles, then $va(G) \leq 2$.\rq\rq According to Corollary~\ref{copa}, the class of unit graphs of finite commutative rings support this conjecture.
\section{The arboricity of the unit graph}
The smallest number of forests into which the edges of a graph can be divided is known as its arboricity. In this section, we shall describe all finite commutative rings with arboricity less than or equal to two on their unit graph. Let us review the fundamental finding about the arboricity of a graph. 

	\begin{proposition}\cite[Theorem 4.2]{Fatehi+Khashyarmanesh+Mohammadian}\label{regularity}
		For a graph $G$, $\lceil \frac{\delta(G)+1}{2}\rceil\leq\nu(G)\leq \lceil \frac{\Delta(G)+1}{2}\rceil$. 
	\end{proposition}
	
By applying Proposition~\ref{degree in unit graph} and Proposition~\ref{regularity}, we can determine the arboricity of the unit graph based on $|U(R)|$.	
\begin{theorem}\label{formula} 
		Let $R$ be a finite commutative ring. Then the following holds:
		\begin{itemize}
			\item[(i).] If $2 \notin U(R)$, then $\nu(G(R)) = \left\lceil \frac{|U(R)| + 1}{2} \right\rceil$.
			\item[(ii).] If $2\in U(R)$, then  $\nu(G(R))$ is either $\left\lceil \frac{|U(R)|}{2} \right\rceil$ or $\left\lceil \frac{|U(R)|}{2} \right\rceil+1.$  
\end{itemize}
	\end{theorem}
	
For any graph $G$, it is evident that $\nu(G) = 1$ if and only if $va(G) = 1$, which in turn occurs if and only if $G$ is a forest. Thus, by Theorem~\ref{forest in unit graph}, we obtain the following result.
	\begin{theorem} \label{arb1}
		Let $R$ be a finite commutative ring. Then $\nu (G(R))=1$ if and only if $R\cong \Z_3$ or $\underbrace{\Z_2\times \cdots \times \Z_2}_{\ell-{\text times}}$ where $\ell \in \Z^+$.
	\end{theorem}
 
We conclude the article by providing a characterization of all finite commutative rings whose unit graph has an arboricity two.
	\begin{theorem}\label{arboricity-2}
		Let $R$ be a finite commutative ring with $\nu (G(R))=2$. Then $R$ is isomorphic to one of the following rings: 
		$$\Z_4,\Z_2[x]/(x^2),\F_4,\Z_5,\Z_3\times \Z_3,(\Z_2)^\ell\times \Z_3, (\Z_2)^\ell\times \Z_4, (\Z_2)^\ell\times \Z_2[x]/(x^2), (\Z_2)^\ell\times \F_4$$ where $\ell\geq 1$ and $(\Z_2)^\ell=\underbrace{\Z_2\times \cdots \times \Z_2}_{\ell-{\text times}}$.
	\end{theorem}
	\begin{proof}
Suppose $2\notin U(R)$. Then, by Theorem~\ref{formula}, $|U(R)|\in \{2,3\}$. Thus $R$ is isomorphic to one of the following rings: 
		$$\Z_4, \Z_2[x]/ (x^2),\F_4,(\Z_2)^\ell\times S$$ where $\ell\geq 1$ and $S$ is isomorphic to one of  $\Z_3$, $\Z_4$, $\Z_2[x]/(x^2)$ or $\F_4$. 
Conversely, by Theorem~\ref{formula}, we get $\nu (G(\Z_4))=\nu (G(\Z_2[x]/(x^2)))=\nu (G(\F_4))=\nu (G(\Z_2)^\ell\times S)=2$.
		
Suppose $2\in U(R)$. Then by Theorem~\ref{formula}, $2\leq |U(R)|\leq 4$. Therefore $R$ is isomorphic to $\Z_5$ or $\Z_3\times \Z_3$.
For the ring $\Z_5$, the graph $G(\Z_5)$ is the union of two paths formed by $\{4, 2, 0, 3, 1\}$ and $\{3, 4, 0, 1, 2\}$ and so $\nu (G(\Z_5))=2$.
For the ring $\Z_3\times \Z_3$, the two paths $\{(1,1), (0, 0), (2, 2), (2, 0), (0, 2), (1, 2), (1, 0), (0, 1), (2, 1)\}$ and $\{(1,2), (0, 0), (2, 1), (2, 0), (0, 1), (1, 1), (1, 0), (0, 2), (2, 2)\}$ of $G(\Z_3\times \Z_3)$ partite the edges of $G(\Z_3\times \Z_3)$ into a forest. Therefore $\nu (G(\Z_3\times \Z_3))=2$.
	\end{proof}


\section*{Declarations}


\subsection*{\bf Ethical approval}\ \\[-0.3cm]

\noindent Not applicable.


\subsection*{\bf Competing interests}\ \\[-0.3cm]

\noindent The authors declare that there are no conflict of interests.


\subsection*{\bf Authors' contributions}\ \\[-0.3cm]

\noindent All authors have contributed equally to this work.


\subsection*{\bf Funding}\ \\[-0.3cm]

\noindent The research of T. Asir was in part supported by a grant from The Council of Scientific and Industrial Research, India (CSIR Project -- Ref. 25[22488]/2022). \\[-0.3cm]


\subsection*{\bf Availability of data and materials}\ \\[-0.3cm]

\noindent Data sharing not applicable to this work as no datasets were generated or analysed during the current study.



\end{document}